\documentclass[microtype]{gtpart}     
\usepackage[bottom=1.5in]{geometry}

\usepackage[utf8]{inputenc}
\usepackage[T1]{fontenc}
\usepackage[english]{babel}
\usepackage{lmodern, natbib, enumitem}
\usepackage{stmaryrd}
\usepackage{relsize}
\usepackage{listofitems}

\usepackage{wrapfig} 
\usepackage{pinlabel}
\usepackage{tikz}
\usepackage{tikz-3dplot}
\usetikzlibrary{patterns}
\usepackage{xcolor}

\usetikzlibrary{shapes,patterns,plotmarks}
\usetikzlibrary{arrows}
\usepackage{amsfonts, amscd, amssymb}

\usepackage{array}\usepackage{multirow}
\usepackage{graphics, mathabx}

\usepackage[babel=true]{csquotes}
\usepackage{url}
    
\usepackage[all]{xy}
\definecolor{darkgreen}{rgb}{0.0, 0.7, 0.13}
\definecolor{darkred}{rgb}{0.5, 0.0, 0.1}
\title{There are Vassiliev $1$-cocycles in $\R^3$\\beyond Teiblum--Turchin}

\author{Arnaud Mortier} 


\arxivreference{math.GT/1408.5318}
\arxivpassword{zbvj9}

\volumenumber{}
\issuenumber{}
\publicationyear{}
\papernumber{}
\startpage{}
\endpage{}
\doi{}
\MR{}
\Zbl{}
\received{}
\revised{}
\accepted{}
\published{}
\publishedonline{}
\proposed{}
\seconded{}
\corresponding{}
\editor{}
\version{}

  \theoremstyle{plain}
\newtheorem{theorem}{Theorem}[section]
\newtheorem{proposition}[theorem]{Proposition}

\newtheorem{lemma}[theorem]{Lemma}

\newcommand{\hz}{\hat{Z}}

  \theoremstyle{definition}

 \makeatletter
\let\c@lemma=\c@theorem
\let\c@example=\c@theorem
\let\c@definition=\c@theorem
\let\c@remark=\c@theorem
\let\c@conjecture=\c@theorem
\makeatother

\renewcommand{\R}{\mathbb{R}}

\renewcommand{\i}{\iota}

\newcommand{\CC}{C\nolinebreak\hspace{-.05em}\raisebox{.4ex}{\tiny\bf +}\nolinebreak\hspace{-.10em}\raisebox{.4ex}{\tiny\bf +}}

\numberwithin{equation}{section}

\begin{document}
\begin{abstract}    
\footnotesize
Despite the vast efforts displayed since $1990$ to study Vassiliev's cohomology of spaces of embeddings, to this day it is still not known whether there are more than one non-trivial Vassiliev $1$-cocycles of long knots in $\R^3$. We give here a positive answer to that question with one degree $4$ and three independent degree $5$ cocycles. The proof relies on a recent result by Moriya \citep{MoriyaCollapseVas}, building up on the work of  Sinha \citep{SinhaOp,SinhaTop}, Turchin \citep{TourtchineOtherSide}, and himself \citep{MoriyaCollapseSin} (see also \citep{Tsopméné}). Moriya showed that the Vassiliev spectral sequence degenerates at the $E_1$-page over $\Q$, whereby Vassiliev $1$-cocycles can now be detected via their principal part, or equivalently a weight system as defined in \citep{K1}.
We discuss the evaluation of the cocycles on the Gramain loop, and show that a weight system that integrates non-trivially on that loop on the Kontsevich side cannot be trivial on the Vassiliev side.
The \CC/SQL programs that were used to find weight systems are available including their source code in a GitHub repository.
\end{abstract}

\maketitle

\tableofcontents
\newpage

\subsection*{Acknowledgements}
I wish to express my gratitude to Butian Zhang for making me aware of Syunji Moriya's works.

\subsection*{AI statement}

Between May 27th and July 1st 2024, we used ChatGPT to help setting up the structure of the programs that allowed us to find the weight systems presented in this paper.

\section{Introduction}\label{sec:0}

In 1995, D. Teiblum and V. Turchin found the first non-trivial $1$-cocycle of the space of long knots in $\R^3$, and proved that it was the only example in degree $3$ (or lower) in the sense of Vassiliev. Ever since, the search for another example (by other means than solving an unreasonably large system of equations) has been a cat and mouse game where a number of new constructions arose, which were either missing an actual proof of a relationship with Vassiliev's higher cohomology (see \citep{FT1cocycles, MortierCADS, K1} and more recently \citep{Butian1coc}), or missing the computational resources to go further than degree $3$ (see \citep{SakaiKanou, Sakai1}).

From a different perspective, Sinha \citep{SinhaOp,SinhaTop} introduced a cosimplicial model of the space of knots and derived a spectral sequence, which proved closely related to Vassiliev's: Turchin \citep{TourtchineOtherSide} showed that, up to a bigrading shift, the groups in Sinha's $E_2$-page are isomorphic to those in Vassiliev's $E_1$-page, regardless of the ring of coefficients;
Moriya \citep{MoriyaCollapseVas} proved that the limiting pages of the two sequences are isomorphic as well provided that the coefficient ring is a field, up to the same bigrading shift.
Meanwhile, Moriya \citep{MoriyaCollapseSin} and independently Songhafouo Tsopméné \citep{Tsopméné}, had proved  that the Sinha spectral sequence collapses at the $E_2$-page over $\Q$. Putting these results together, Moriya \citep{MoriyaCollapseVas} proves that the Vassiliev spectral sequence collapses at the $E_1$-page over $\Q$---thus filling a gap in the literature often referred to as unpublished work by Kontsevich.

Vassiliev \citep{Vassiliev1990} calls an element of the group $E_1^{-m,m+d}$ a \textit{principal part} of the $d$-cocycle of degree $m$ that it detects. It is a linear combination of chord diagrams of various kinds. In \citep{K1}, we conjectured that a $1$-cocycle is entirely determined by the \textit{weight system} of a principal part---which essentially means the part of it that consists of chord diagrams with as many isolated chords as possible ($m-2$ for a $1$-cocycle of degree $m$). Following ideas of Kontsevich \citep{Kontsevich} and of Birman--Lin \citep{BirmanLin} who had laid the groundwork in the case of classical invariants, we described a set of equations that rules weight systems of $1$-cocycles, similar to the well-known $1T$ and $4T$ relations for classical invariants.

Subsequently, we wrote a computer program to solve these equations, made public with the source code and a readme file at \citep{GitHubWS}. Every solution $w$ found can be assessed in either of two ways. Going the Vassiliev way, one can try to complete $w$ into a full principal part (which we conjecture is always possible), then prove that it is non-trivial in $E_1^{-m,m+1}$ and therefore detects a non-trivial $1$-cocycle by Moriya's theorem.
Going the Kontsevich way, one can integrate $w$ into a classical weight system of a knot invariant (using the recipe from \citep[Section 5.2]{K1} to evaluate a weight system over the Gramain cycle):
whenever the result of this integration is non-trivial, it then follows that the pairing $\left\langle w , \hz^1(\cdot)\right\rangle$ defines a non-trivial $1$-cocycle in the space of knots, which we conjecture to be cohomologous to $\left[w\right]$ in $E_\infty^{-m,m+1}$. Note that recent results by Zhang \cite{Butian1coc} suggest that there are non-trivial Vassiliev cocycles that identically vanish on the Gramain loop; these will not be detected via the second method given above. 

We show in this paper the results obtained by these methods in degree $4$ and in degree $5$. All chord diagrams are oriented counterclockwise, with the base point at the top.

\section{Weight systems of \texorpdfstring{$1$}{1}-cocycles of degree $4$}

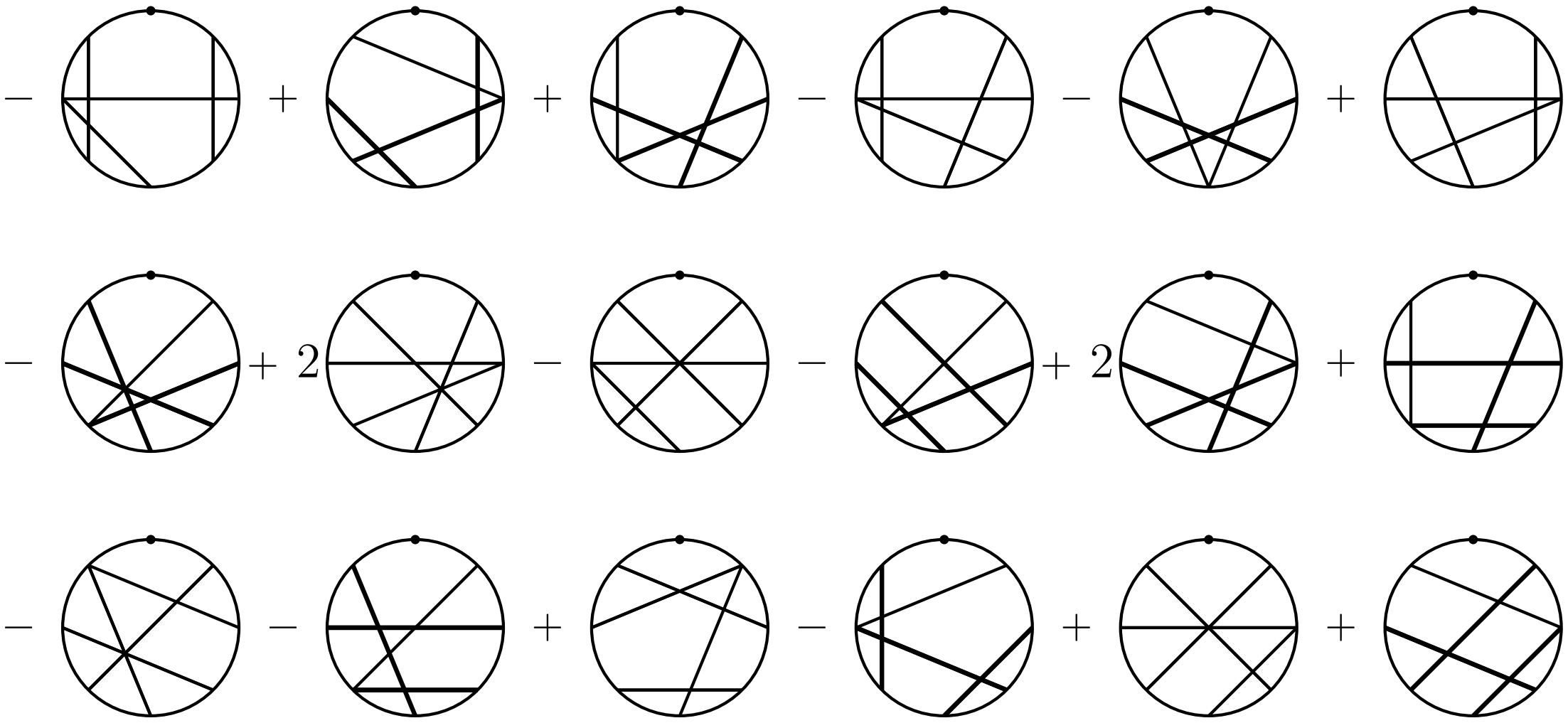
\begin{figure}[h!]
\centerline{\begin{tikzpicture}[scale=0.41]
    \setsepchar{;/,}       

\def\n{7}
\readlist\diags{3,4,1,2,7,2,5;6,4,6,2,7,1,5;3,5,1,7,2,3,4;3,5,1,7,2,2,4;4,5,6,1,2,3,4;4,6,6,1,7,2,5;4,5,6,1,2,3,3;5,6,6,7,1,2,4;5,4,7,2,1,2,3;5,4,6,2,1,3,3;6,5,6,7,2,1,4;3,6,1,7,3,2,4;4,5,7,1,2,1,3;4,6,5,1,3,2,3;6,7,5,7,3,1,2;3,5,1,6,2,4,2;5,6,7,6,1,2,3;6,5,7,6,2,1,3}
\readlist\coeffs{-1;1;1;-1;-1;1;-1;2;-1;-1;2;1;-1;-1;1;-1;1;1}

    \pgfmathtruncatemacro{\nn}{\n-1}
    
    \foreach \u in {1,...,\diagslen} {
        
        \pgfmathtruncatemacro{\v}{6*Mod(\u-1,6)}
        \pgfmathtruncatemacro{\w}{-6*floor((\u-1)/6)}
        
        \draw[thick] (\v,\w) circle (2cm);
        
        \ifnum\u=1
        
        \ifnum\coeffs[\u,1]=1
        \else
        \ifnum\coeffs[\u,1]=-1
        \node at (\v-3,\w) {\larger[1]$-$};
        \else
        \node at (\v-3,\w) {\larger[1]$~\coeffs[\u,1]$};
        \fi
        \fi

        \else

        \ifnum\coeffs[\u,1]<0
        \pgfmathtruncatemacro{\ab}{-\coeffs[\u,1]}

        \ifnum \ab=1
        \node at (\v-3,\w) {\larger[1]$-$};
        \else
        \node at (\v-3,\w) {\larger[1]$-~\ab$};
        \fi

        \else
        \ifnum \coeffs[\u,1]=1
        \node at (\v-3,\w) {\larger[1]$+$};        
        \else
        \node at (\v-3,\w) {\larger[1]$+~\coeffs[\u,1]$};
        \fi
        \fi

        \fi

        \coordinate (P0) at (\v,2+\w);
        \fill (P0) circle (3pt) node[above right] {};
        
        \foreach \i in {1,...,\n} {
            \pgfmathparse{90+360/(\n+1)*(\i)}
            \let\angle\pgfmathresult
            \coordinate (P\i) at ({\v+2*cos(\angle)},{\w+2*sin(\angle)});
        }
        
        \def\booltestinit{0}
        \foreach \i [evaluate=\i as \idx using int(\i)] in {2,...,\n} {
            \ifnum\diags[\u,1]=\diags[\u,\idx]
                \xdef\booltestinit{1}
                \breakforeach
            \fi
        }
        
        \def\booltestend{0}
        \foreach \i [evaluate=\i as \idx using int(\i)] in {1,...,\nn} {
            \ifnum\diags[\u,\n]=\diags[\u,\idx]
                \xdef\booltestend{1}
                \breakforeach
            \fi
        }
        
        
        \pgfmathtruncatemacro{\magicprod}{(1-\booltestend)*(1-\booltestinit)}

        
        \ifnum\magicprod=1  
            \foreach \i in {1,...,\n} {
                \draw[thick] (P\i) -- (P\diags[\u,\i]);
            }
        \else
            \ifnum\booltestend=1
                \draw[thick] (P\n) -- (P\diags[\u,\n]);
            \else
                \draw[very thick] (P\n) -- (P\diags[\u,\n]);
            \fi
            
            \ifnum\booltestinit=1
                \draw[thick] (P1) -- (P\diags[\u,1]);
            \else
                \draw[very thick] (P1) -- (P\diags[\u,1]);
            \fi
            
            \ifnum\booltestend=1
                \foreach \i [evaluate=\i as \start using int(\i)] in {2,...,\nn} {
                    \ifnum\diags[\u,\i]>1
                        \ifnum\diags[\u,\i]<\n
                            \draw[very thick] (P\start) -- (P\diags[\u,\i]);
                        \fi
                    \fi
                }
            \else
                \ifnum\booltestinit=1
                    \foreach \i [evaluate=\i as \start using int(\i)] in {2,...,\nn} {
                        \ifnum\diags[\u,\i]>1
                            \ifnum\diags[\u,\i]<\n
                                \draw[very thick] (P\start) -- (P\diags[\u,\i]);
                            \fi
                        \fi
                    }
                \fi
            \fi
        \fi
    }
    \node at (0,3.5) {\larger[1]$w_4^1 = $};
\end{tikzpicture}}
\caption{The only weight system of degree $4$ that integrates non-trivially on the Gramain loop.}\label{w4}
\end{figure}

The programs \citep{GitHubWS} find $70$ linearly independent solutions to the "higher $1T/4T$ equations" in degree $4$, only one of which integrates non-trivially on the Gramain cycle. This weight system is presented in Figure~\ref{w4}. Zhang's cocycle $\beta_1$ from \citep{Butian1coc} is likely to be found amongst the remaining $69$ solutions.

\subsection{The Kontsevich side -- evaluation on the Gramain cycle}\label{sec:kont4}
Let $\hz$ denote the classical Kontsevich integral, $\hz^1$ the Kontsevich integral of order $1$, $\operatorname{Rot(K)}$ the Gramain cycle of a long knot $K$ and $v_3$ the Vassiliev invariant of degree $3$ that takes values $1$ (respectively, $-1$) on the positive (respectively, negative) trefoil, and $0$ on the unknot, then

\begin{proposition}
For any long knot $K$, $$\left\langle w_4^1 , \hz^1(\operatorname{Rot}(K))\right\rangle = 2v_3(K).$$
\end{proposition}

\begin{figure}[h!]
\centerline{
\begin{tikzpicture}[scale=0.41]
    \setsepchar{;/,}       

\def\n{7}
\readlist\diags{3,4,1,2,7,2,5;6,4,6,2,7,1,5;3,5,1,7,2,3,4;3,5,1,7,2,2,4;4,5,6,1,2,3,4;4,6,6,1,7,2,5;4,5,6,1,2,3,3;5,6,6,7,1,2,4;5,4,7,2,1,2,3;5,4,6,2,1,3,3;6,5,6,7,2,1,4;3,6,1,7,3,2,4;4,5,7,1,2,1,3;4,6,5,1,3,2,3;6,7,5,7,3,1,2;3,5,1,6,2,4,2;5,6,7,6,1,2,3;6,5,7,6,2,1,3}
\readlist\coeffs{-1;1;1;-1;-1;1;-1;2;-1;-1;2;1;-1;-1;1;-1;1;1}

    \pgfmathtruncatemacro{\nn}{\n-1}
    
    \foreach \u in {1,...,\diagslen} {
        
        \pgfmathtruncatemacro{\v}{6*Mod(\u-1,6)}
        \pgfmathtruncatemacro{\w}{-6*floor((\u-1)/6)}
        
        \draw[thick] (\v,\w) circle (2cm);
        
        \ifnum\u=1
        
        \ifnum\coeffs[\u,1]=1
        \else
        \ifnum\coeffs[\u,1]=-1
        \node at (\v-3,\w) {\larger[1]$-$};
        \else
        \node at (\v-3,\w) {\larger[1]$~\coeffs[\u,1]$};
        \fi
        \fi

        \else

        \ifnum\coeffs[\u,1]<0
        \pgfmathtruncatemacro{\ab}{-\coeffs[\u,1]}

        \ifnum \ab=1
        \node at (\v-3,\w) {\larger[1]$-$};
        \else
        \node at (\v-3,\w) {\larger[1]$-~\ab$};
        \fi

        \else
        \ifnum \coeffs[\u,1]=1
        \node at (\v-3,\w) {\larger[1]$+$};        
        \else
        \node at (\v-3,\w) {\larger[1]$+~\coeffs[\u,1]$};
        \fi
        \fi

        \fi

        \coordinate (P0) at (\v,2+\w);
        \fill (P0) circle (3pt) node[above right] {};
        
        \foreach \i in {1,...,\n} {
            \pgfmathparse{90+360/(\n+1)*(\i)}
            \let\angle\pgfmathresult
            \coordinate (P\i) at ({\v+2*cos(\angle)},{\w+2*sin(\angle)});
        }
        
        \def\booltestinit{0}
        \foreach \i [evaluate=\i as \idx using int(\i)] in {2,...,\n} {
            \ifnum\diags[\u,1]=\diags[\u,\idx]
                \xdef\booltestinit{1}
                \breakforeach
            \fi
        }
        
        \def\booltestend{0}
        \foreach \i [evaluate=\i as \idx using int(\i)] in {1,...,\nn} {
            \ifnum\diags[\u,\n]=\diags[\u,\idx]
                \xdef\booltestend{1}
                \breakforeach
            \fi
        }
        
        
        \pgfmathtruncatemacro{\magicprod}{(1-\booltestend)*(1-\booltestinit)}

        
        \ifnum\magicprod=1  
            \foreach \i in {1,...,\n} {
                \draw[thick, black] (P\i) -- (P\diags[\u,\i]);
            }
        \else
            \ifnum\booltestend=1
                \draw[thick, red] (P\n) -- (P\diags[\u,\n]);
            \else
                \draw[very thick, blue] (P\n) -- (P\diags[\u,\n]);
            \fi
            
            \ifnum\booltestinit=1
                \draw[thick, darkgreen] (P1) -- (P\diags[\u,1]);
            \else
                \draw[very thick, blue] (P1) -- (P\diags[\u,1]);
            \fi
            
            \ifnum\booltestend=1
                \foreach \i [evaluate=\i as \start using int(\i)] in {2,...,\nn} {
                    \ifnum\diags[\u,\i]>1
                        \ifnum\diags[\u,\i]<\n
                            \draw[very thick, blue] (P\start) -- (P\diags[\u,\i]);
                        \fi
                    \fi
                }
            \else
                \ifnum\booltestinit=1
                    \foreach \i [evaluate=\i as \start using int(\i)] in {2,...,\nn} {
                        \ifnum\diags[\u,\i]>1
                            \ifnum\diags[\u,\i]<\n
                                \draw[very thick, blue] (P\start) -- (P\diags[\u,\i]);
                            \fi
                        \fi
                    }
                \fi
            \fi
        \fi
    }
    \node at (0,3.5) {\larger[1]$w_4^1 = $};
\end{tikzpicture}
}
\caption{Integration of the weight system $w_4^1$ on the Gramain loop. Black chords indicate that the diagram vanishes entirely ; blue chords remain unchanged ; green chords vanish, leaving a 3-chord diagram ; red chords vanish and bring a $-1$ factor to the diagram.}\label{w4col}
\end{figure}
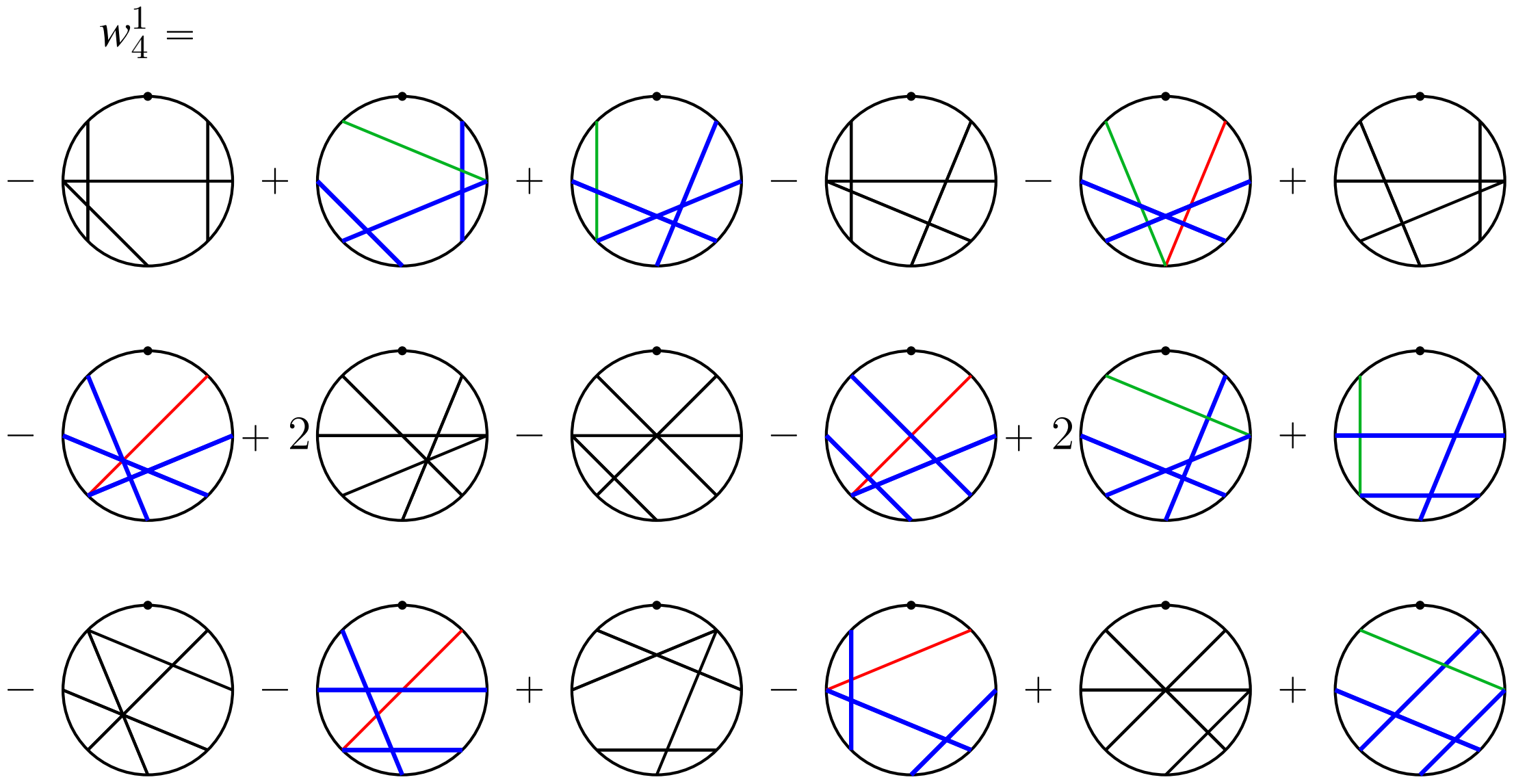

\begin{proof}
Figure \ref{w4col} shows $w_4^1$ with colours that help visualising the integration process, whereby the integrated weight system $\rho(w_4^1)$ is that of $2v_3$. 
Since $$\left\langle w_4^1 , \hz^1(\operatorname{Rot}(\cdot))\right\rangle = \left\langle \rho(w_4^1), \hz(\cdot)\right\rangle $$ by \citep[Section 5.2]{K1} and since $v_3$ is canonical in the sense of Chmutov--Duzhin--Mostovoy \citep[Section 11.2]{CDM}, the identity follows.

\end{proof}

\subsection{The Vassiliev side}

To try and turn a weight system into a principal part of a cocycle, the first step is to apply the change of signs from \citep[Section 5.1]{K1}\footnote{We take this opportunity to mention a typo in the paper, the formula for the sign of a diagram $D$ should read $$S(D)=\prod_{\left\lbrace P,P^\prime\right\rbrace}\operatorname{lk}\left(P,P^\prime\right)$$ where the product runs over all pairs of connected components of the graph in $D$. For completeness, recall that whenever, say $P$ is a single chord with two vertices $a < b$, $\operatorname{lk}(P,P^\prime)$ is defined as the parity of the number of vertices of $P^\prime$ lying between $a$ and $b$.}. This yields the combination $\alpha_4^1(3,2,2)$ presented in Appendix~\ref{Appen:1}, Figure~\ref{alpha322}. The notation follows Vassiliev's \citep{Vassiliev1990} original classification of configurations according to the number of vertices in each connected component of the graphs.

With this in hand, completing $\alpha_4^1(3,2,2)$ into a principal part can relatively easily be done by hand, first computing the $(4,2)$ and $(3,3)$-combinations $\alpha_4^1(4,2)$ and 
$\alpha_4^1(3,3)$ that need to enter the formula to cancel the boundary of $\alpha_4^1(3,2,2)$, then computing the $(5)$-configurations that will cancel the other boundary parts of $\alpha_4^1(4,2)+\alpha_4^1(3,3)$. 
These combinations are shown in Appendix~\ref{Appen:1}, Figures \ref{alpha42} and \ref{alpha5}.

\begin{proposition}
The linear combination $$\alpha_4^1= \alpha_4^1 (3,2,2)+\alpha_4^1 (4,2)+\alpha_4^1 (3,3)+\alpha_4^1 (5)$$ is a non-trivial element of the group $E_1^{-4,5}$ from Vassiliev's spectral sequence. By Moriya's theorem, it detects a non-trivial $1$-cocycle in the space of long knots.
\end{proposition} 

\begin{proof}
Using the incidence signs from \citep{Vassiliev1990} and with the knowledge of \citep{MortierSimplification},
 it is easy to check that $\alpha_4^1$ has no boundary. By Lemma~\ref{FormalDetect}, the non-triviality follows automatically from the fact that $\rho(w_4^1)$ (which we computed in Section~\ref{sec:kont4}) is non-zero.
\end{proof}

\begin{lemma}\label{FormalDetect}
Let $m\geq 2$ be an integer and $\rho$ denote the map of formal integration over the Gramain cycle (see Section~\ref{sec:kont4} and \citep{K1}).
Let $\left[x\right]\in E_1^{-m,m+1}$ be represented by a linear  combination of diagrams $x$ where $x(3, \underbrace{2, \ldots, 2}_{m-2})$ denotes the part with the maximal number of connected components ($m-2$ chords and one $V$). Assume that $x$ involves no diagrams with $m-1$ chords and an isolated star. If $\rho\left(x(3, 2, \ldots, 2)\right)\neq 0$, then $x$ cannot be a boundary.

Moreover, the test can be made on the weight system of $x$: if $\rho\left(\sigma\left(x(3, 2, \ldots, 2)\right)\right)\neq 0$, then $x$ cannot be a boundary. 
\end{lemma}

\begin{proof}
One readily sees that $\rho$ formally vanishes on the boundary of any single diagram with $m$ chords, and any single diagram with $m-2$ chords and a complete triangle. The only exception would be a diagram with $m$ chords, one of which is isolated and located just at the right (or left) of the base point, but such diagrams are excluded by the requirement that $x$ contains no diagrams with isolated stars.

The last sentence follows from the fact that all diagrams involved in the boundary of a single diagram have the same sign $S$, so that if $x$ is a boundary, then either $\sigma(x)=x$ or $\sigma(x)=-x$.
\end{proof}

\section{Weight systems of \texorpdfstring{$1$}{1}-cocycles of degree $5$}

The programs \citep{GitHubWS} find $554$ linearly independent solutions to the higher $1T/4T$ equations in degree $5$, five of which integrate non-trivially on the Gramain cycle. Moreover, the five integrated solutions together span the whole dimension $3$ space of classical weight systems of degree $4$, which means that up to degree $5$, $\hz^1\left(\operatorname{Rot}(\cdot )\right)$ contains as much information about knots as $\hz$ does.
\newpage

\begin{figure}[h!]
\centerline{
\begin{tikzpicture}[scale=0.3]
    \setsepchar{;/,}       

\def\n{9}
\readlist\diags{8,5,6,7,2,3,4,1,7;5,8,6,7,1,3,4,2,7;5,8,7,6,1,4,3,2,7;7,4,8,2,4,9,1,3,6;8,4,7,2,4,9,3,1,6;7,5,8,5,2,9,1,3,6;8,5,7,5,2,9,3,1,6;5,7,8,6,1,4,2,3,7;4,7,8,1,4,9,2,3,6;5,7,8,5,1,9,2,3,6;5,7,8,6,1,4,2,3,6;5,8,9,6,1,4,9,2,3;4,8,7,1,4,9,3,2,6;5,8,7,5,1,9,3,2,6;5,8,7,6,1,4,3,2,6;5,9,8,6,1,4,9,3,2;4,7,5,1,3,9,2,5,6;8,5,6,9,2,3,9,1,4;8,5,6,7,2,3,4,1,6;7,6,5,8,3,2,1,4,6;4,7,5,1,3,9,2,4,6;4,7,6,1,8,3,2,5,6;5,8,6,8,1,3,9,2,7;6,7,5,8,3,1,2,4,6;6,7,5,8,3,1,2,4,5;7,8,5,9,3,9,1,2,4;7,6,5,8,3,2,1,4,5;8,7,5,9,3,9,2,1,4;5,8,5,7,1,9,4,2,6;5,8,6,7,1,3,4,2,6;5,9,6,8,1,3,9,4,2;6,8,5,7,3,1,4,2,6;6,8,5,7,3,1,4,2,5;8,9,5,7,3,9,4,1,2;6,9,5,7,3,1,4,6,2;6,9,5,7,3,1,4,5,2;8,9,5,7,3,8,4,1,2;4,5,7,1,2,9,3,5,6;8,4,6,2,9,3,4,1,5;3,5,1,8,2,9,3,4,6;4,6,7,1,8,2,3,5,6;7,5,7,8,2,9,1,4,6;8,5,7,9,2,9,3,1,4;3,6,1,8,9,2,3,4,5;4,7,8,1,9,1,2,3,5;6,7,7,8,9,1,2,4,5;6,7,8,8,9,1,2,3,5;6,5,8,9,2,1,2,3,4;7,6,8,8,9,2,1,3,5;7,6,6,8,9,2,1,4,5;8,6,7,8,9,2,3,1,5;8,6,6,7,9,2,4,1,5;3,7,1,8,9,3,2,4,5;4,7,6,1,9,3,2,3,5;5,8,7,8,1,9,3,2,6;5,6,8,9,1,2,1,3,4;8,7,6,8,9,3,2,1,5;4,8,6,1,9,3,4,2,5;5,6,7,9,1,2,3,1,4;6,8,7,7,9,1,3,2,5;7,8,6,7,9,3,1,2,5;8,9,6,7,9,3,4,1,2;6,9,7,7,8,1,3,5,2;7,9,6,7,8,3,1,5,2;8,9,6,7,8,3,4,1,2;6,4,8,2,9,1,4,3,5;3,5,1,7,2,9,4,3,6;4,5,8,1,2,9,4,3,6;3,6,1,7,9,2,4,3,5;4,8,7,1,9,1,3,2,5;4,6,7,1,9,2,3,2,5;5,7,8,7,1,9,2,3,6;7,6,8,7,9,2,1,3,5;5,8,6,9,1,3,1,2,4;5,7,6,9,1,3,2,1,4;6,5,9,7,2,1,4,5,3;5,6,9,7,1,2,4,5,3;6,7,9,7,8,1,2,5,3;7,6,9,7,8,2,1,5,3;7,9,5,8,3,5,1,4,2;6,5,7,9,2,1,3,5,4;3,6,1,9,8,2,3,5,4;3,7,1,9,8,1,2,5,4;4,6,7,1,8,2,3,5,4;6,7,7,9,8,1,2,5,4;6,5,9,8,2,1,2,4,3;7,6,6,9,8,2,1,5,4;4,7,6,1,8,3,2,5,4;5,6,9,8,1,2,1,4,3;6,7,6,9,8,1,2,5,4;6,8,7,9,8,1,3,2,4;7,9,6,8,6,3,1,4,2}
\readlist\coeffs{1;1;1;-1;-1;1;1;1;1;-1;-1;-1;1;-1;-1;-1;1;-1;-1;1;-1;-1;1;1;-1;-1;-1;-1;-1;-1;-1;1;-1;1;1;-1;-1;1;-1;1;-1;1;-1;1;-1;1;1;-1;1;1;1;1;1;-1;1;-1;1;-1;-1;1;1;1;1;1;-1;1;1;1;1;-1;-1;1;1;-1;-1;-1;-1;1;1;-1;-1;1;1;1;1;-1;1;1;-1;1;1;1}

    \pgfmathtruncatemacro{\nn}{\n-1}
    
    \foreach \u in {1,...,\diagslen} {
        
        \pgfmathtruncatemacro{\v}{6*Mod(\u-1,9)}
        \pgfmathtruncatemacro{\w}{-6*floor((\u-1)/9)}
        
        \draw[thick] (\v,\w) circle (2cm);
        
        \ifnum\u=1
        
        \ifnum\coeffs[\u,1]=1
        \else
        \ifnum\coeffs[\u,1]=-1
        \node at (\v-3,\w) {\larger[1]$-$};
        \else
        \node at (\v-3,\w) {\larger[1]$~\coeffs[\u,1]$};
        \fi
        \fi

        \else

        \ifnum\coeffs[\u,1]<0
        \pgfmathtruncatemacro{\ab}{-\coeffs[\u,1]}

        \ifnum \ab=1
        \node at (\v-3,\w) {\larger[1]$-$};
        \else
        \node at (\v-3,\w) {\larger[1]$-~\ab$};
        \fi

        \else
        \ifnum \coeffs[\u,1]=1
        \node at (\v-3,\w) {\larger[1]$+$};        
        \else
        \node at (\v-3,\w) {\larger[1]$+~\coeffs[\u,1]$};
        \fi
        \fi

        \fi

        \coordinate (P0) at (\v,2+\w);
        \fill (P0) circle (3pt) node[above right] {};
        
        \foreach \i in {1,...,\n} {
            \pgfmathparse{90+360/(\n+1)*(\i)}
            \let\angle\pgfmathresult
            \coordinate (P\i) at ({\v+2*cos(\angle)},{\w+2*sin(\angle)});
        }
        
        \def\booltestinit{0}
        \foreach \i [evaluate=\i as \idx using int(\i)] in {2,...,\n} {
            \ifnum\diags[\u,1]=\diags[\u,\idx]
                \xdef\booltestinit{1}
                \breakforeach
            \fi
        }
        
        \def\booltestend{0}
        \foreach \i [evaluate=\i as \idx using int(\i)] in {1,...,\nn} {
            \ifnum\diags[\u,\n]=\diags[\u,\idx]
                \xdef\booltestend{1}
                \breakforeach
            \fi
        }
        
        
        \pgfmathtruncatemacro{\magicprod}{(1-\booltestend)*(1-\booltestinit)}

        
        \ifnum\magicprod=1  
            \foreach \i in {1,...,\n} {
                \draw[thick, black] (P\i) -- (P\diags[\u,\i]);
            }
        \else
            \ifnum\booltestend=1
                \draw[thick, red] (P\n) -- (P\diags[\u,\n]);
            \else
                \draw[very thick, blue] (P\n) -- (P\diags[\u,\n]);
            \fi
            
            \ifnum\booltestinit=1
                \draw[thick, darkgreen] (P1) -- (P\diags[\u,1]);
            \else
                \draw[very thick, blue] (P1) -- (P\diags[\u,1]);
            \fi
            
            \ifnum\booltestend=1
                \foreach \i [evaluate=\i as \start using int(\i)] in {2,...,\nn} {
                    \ifnum\diags[\u,\i]>1
                        \ifnum\diags[\u,\i]<\n
                            \draw[very thick, blue] (P\start) -- (P\diags[\u,\i]);
                        \fi
                    \fi
                }
            \else
                \ifnum\booltestinit=1
                    \foreach \i [evaluate=\i as \start using int(\i)] in {2,...,\nn} {
                        \ifnum\diags[\u,\i]>1
                            \ifnum\diags[\u,\i]<\n
                                \draw[very thick, blue] (P\start) -- (P\diags[\u,\i]);
                            \fi
                        \fi
                    }
                \fi
            \fi
        \fi
    }
        \node at (0,3.5) {\larger[1]$w_5^1 = $};
\end{tikzpicture}
}
\caption{The shortest non-trivial weight system of degree $5$.}\label{alpha5}
\end{figure}
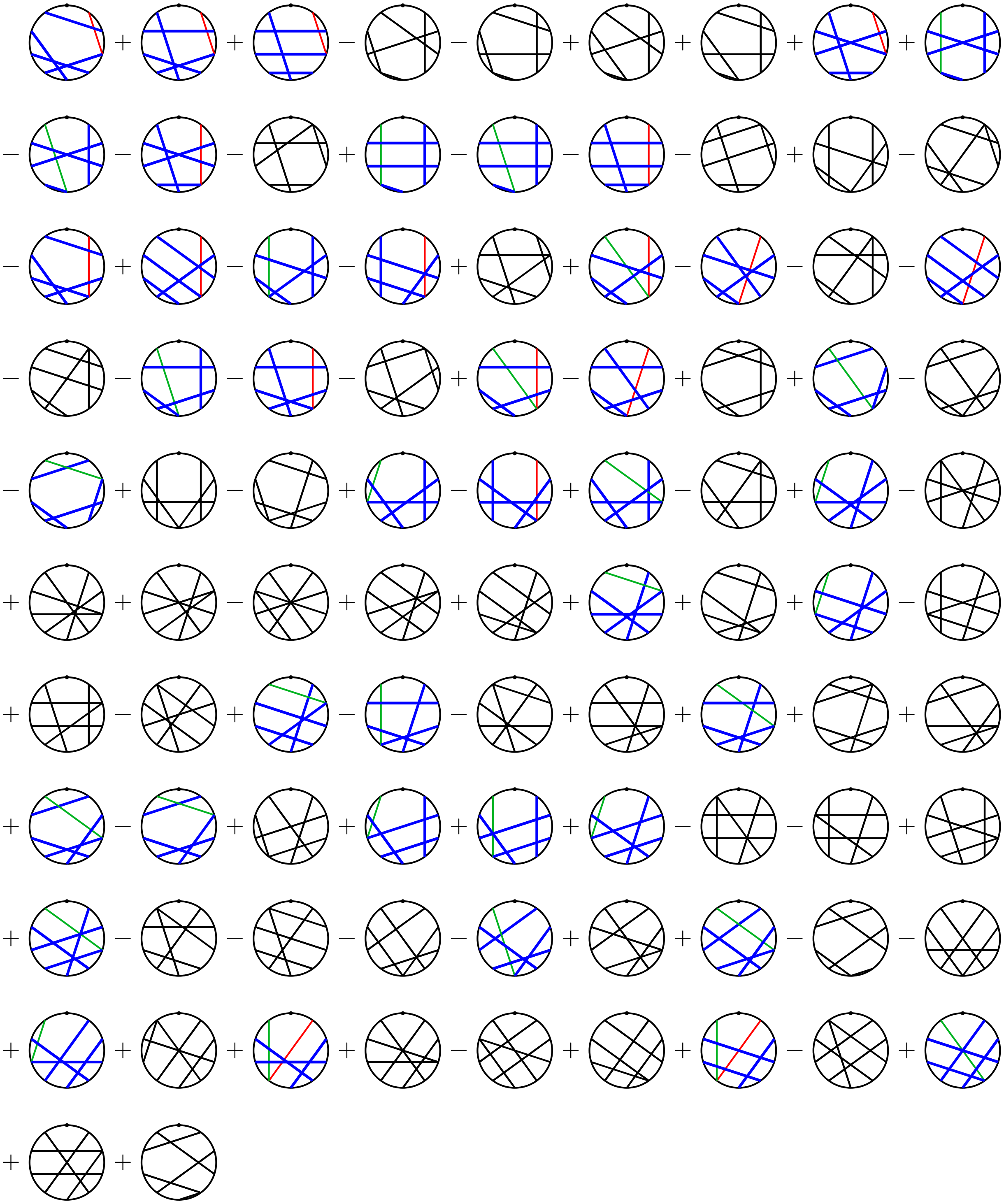

\newgeometry{bottom=0mm}

\appendix

\section{\texorpdfstring{Combinations that complete the principal part $\alpha_4^1$}\ }\label{Appen:1}

\begin{figure}[h!]
\centerline{
\begin{tikzpicture}[scale=0.35]
    \setsepchar{;/,}       

\def\n{7}
\readlist\diags{3,4,1,2,7,2,5;6,4,6,2,7,1,5;3,5,1,7,2,3,4;3,5,1,7,2,2,4;4,5,6,1,2,3,4;4,6,6,1,7,2,5;4,5,6,1,2,3,3;5,6,6,7,1,2,4;5,4,7,2,1,2,3;5,4,6,2,1,3,3;6,5,6,7,2,1,4;3,6,1,7,3,2,4;4,5,7,1,2,1,3;4,6,5,1,3,2,3;6,7,5,7,3,1,2;3,5,1,6,2,4,2;5,6,7,6,1,2,3;6,5,7,6,2,1,3}
\readlist\coeffs{-1;1;-1;1;1;-1;1;2;1;-1;-2;1;-1;-1;-1;-1;-1;1}

    \pgfmathtruncatemacro{\nn}{\n-1}
    
    \foreach \u in {1,...,\diagslen} {
        
        \pgfmathtruncatemacro{\v}{6*Mod(\u-1,6)}
        \pgfmathtruncatemacro{\w}{-6*floor((\u-1)/6)}
        
        \draw[thick] (\v,\w) circle (2cm);
        
        \ifnum\u=1
        
        \ifnum\coeffs[\u,1]=1
        \else
        \ifnum\coeffs[\u,1]=-1
        \node at (\v-3,\w) {\larger[1]$-$};
        \else
        \node at (\v-3,\w) {\larger[1]$~\coeffs[\u,1]$};
        \fi
        \fi

        \else

        \ifnum\coeffs[\u,1]<0
        \pgfmathtruncatemacro{\ab}{-\coeffs[\u,1]}

        \ifnum \ab=1
        \node at (\v-3,\w) {\larger[1]$-$};
        \else
        \node at (\v-3,\w) {\larger[1]$-~\ab$};
        \fi

        \else
        \ifnum \coeffs[\u,1]=1
        \node at (\v-3,\w) {\larger[1]$+$};     
        \else
        \node at (\v-3,\w) {\larger[1]$+~\coeffs[\u,1]$};
        \fi
        \fi

        \fi

        \coordinate (P0) at (\v,2+\w);
        \fill (P0) circle (3pt) node[above right] {};
        
        \foreach \i in {1,...,\n} {
            \pgfmathparse{90+360/(\n+1)*(\i)}
            \let\angle\pgfmathresult
            \coordinate (P\i) at ({\v+2*cos(\angle)},{\w+2*sin(\angle)});
        }
        
        
            \foreach \i in {1,...,\n} {
                \draw[thick, black] (P\i) -- (P\diags[\u,\i]);
            }
    }
    \node at (0,3.5) {\larger[1]$\alpha_4^1 (3,2,2) = $};
\end{tikzpicture}
}
\caption{The part of $\alpha_4^1$ made of diagrams with two chords and a "$V$".}\label{alpha322}
\end{figure}
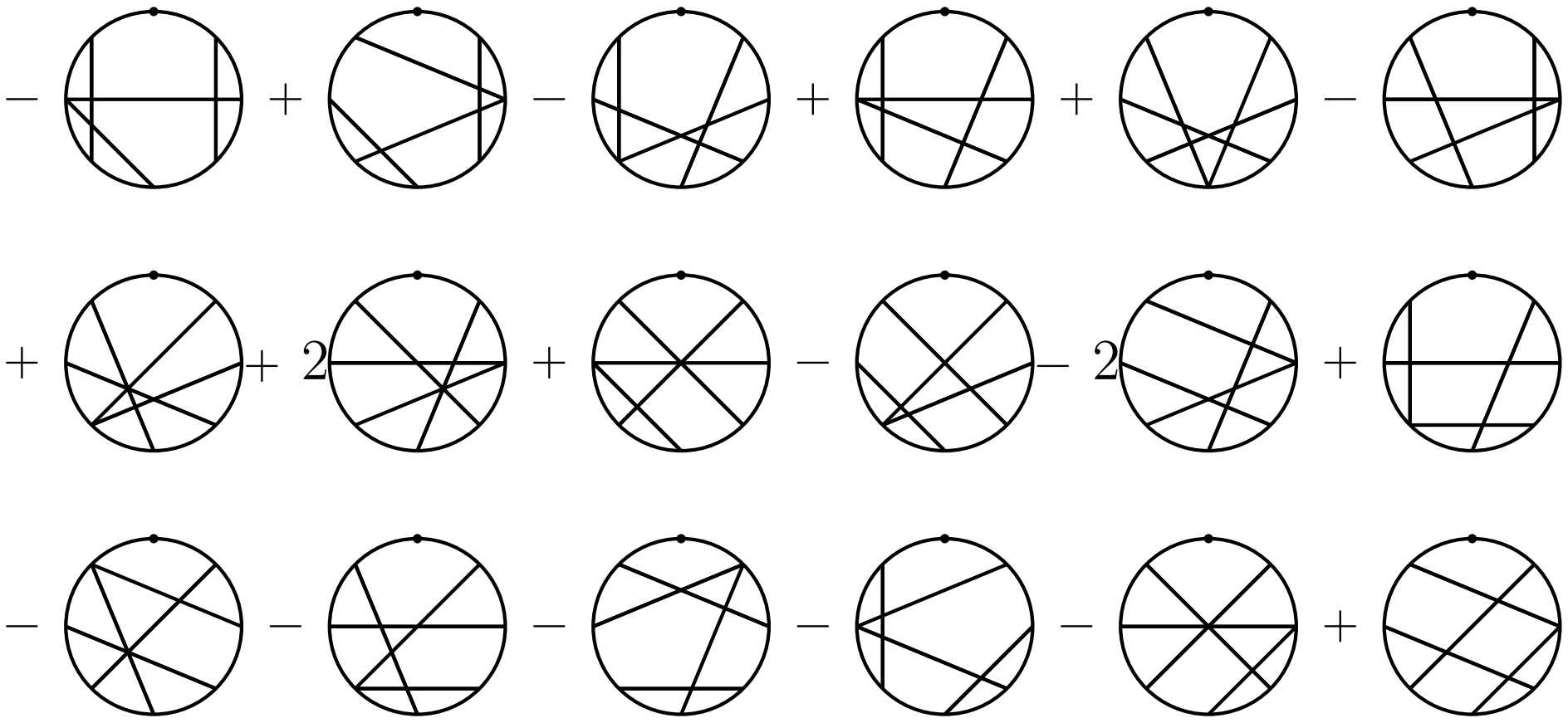

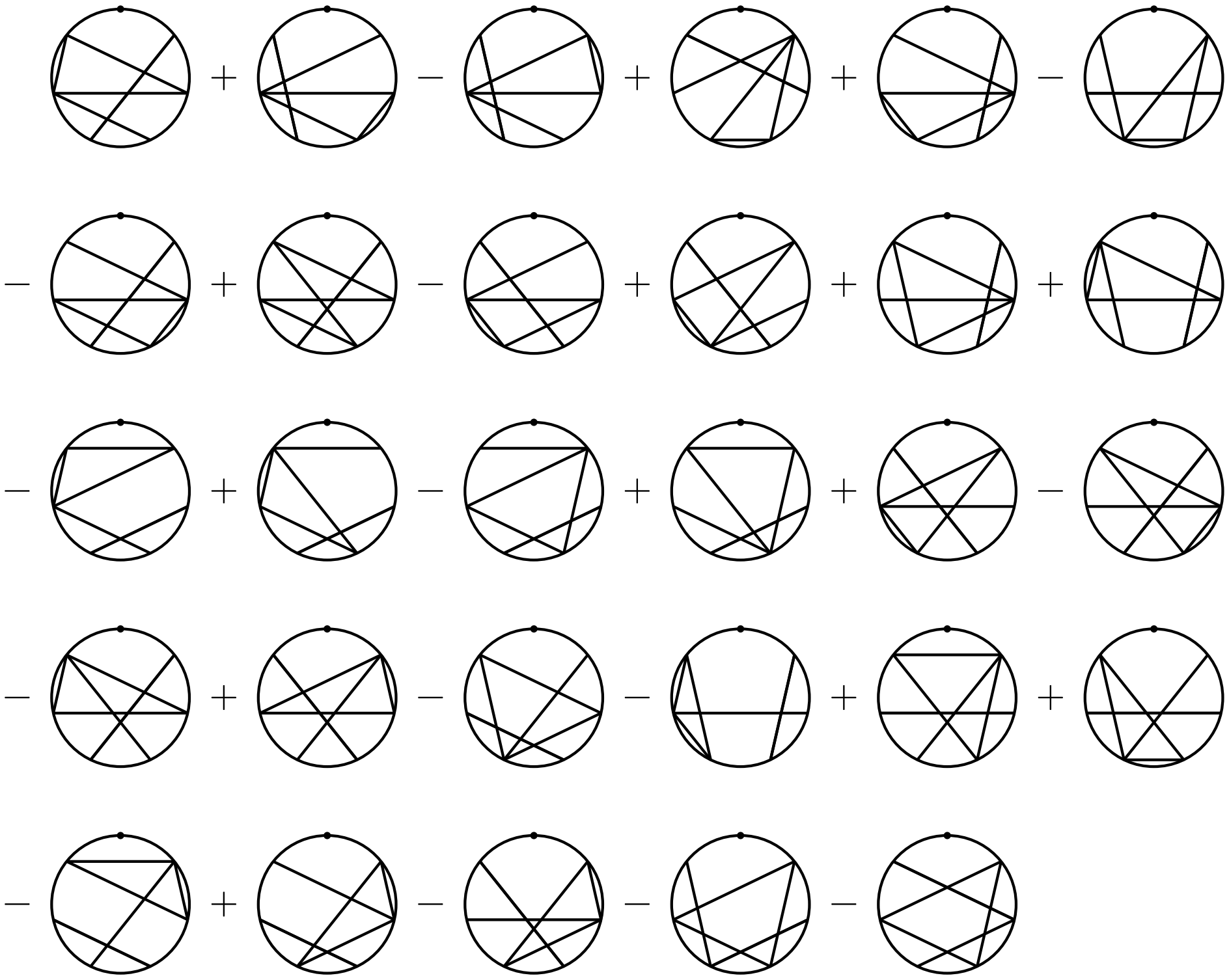
\begin{figure}[h!]
\centerline{
\begin{tikzpicture}[scale=0.35]
    \setsepchar{;/,}       

\def\n{6}
\readlist\diags{2,5,6,2,1,3;3,4,1,5,2,2;3,5,1,2,6,2;5,6,4,6,1,3;5,3,5,6,2,4;3,5,4,6,2,3;5,4,6,5,2,3;4,5,6,2,1,3;4,3,5,1,2,2;4,3,6,1,3,2;3,5,5,6,1,4;2,5,1,6,1,4;2,6,5,2,3,1;2,4,5,1,3,1;6,4,5,6,3,2;4,4,5,6,3,1;4,3,6,1,2,2;4,5,6,5,1,3;2,5,6,1,1,3;4,5,6,1,6,2;3,4,5,2,1,3;2,3,1,6,2,4;4,5,6,6,2,1;3,5,4,1,2,3;5,4,6,2,6,1;5,4,5,2,6,3;4,5,5,1,6,3;3,4,5,6,3,2;5,4,5,6,1,2}
\readlist\coeffs{1;1;-1;1;1;-1;-1;1;-1;1;1;1;-1;1;-1;1;1;-1;-1;1;-1;-1;1;1;-1;1;-1;-1;-1}

    \pgfmathtruncatemacro{\nn}{\n-1}
    
    \foreach \u in {1,...,\diagslen} {
        
        \pgfmathtruncatemacro{\v}{6*Mod(\u-1,6)}
        \pgfmathtruncatemacro{\w}{-6*floor((\u-1)/6)}
        
        \draw[thick] (\v,\w) circle (2cm);
        
        \ifnum\u=1
        
        \ifnum\coeffs[\u,1]=1
        \else
        \ifnum\coeffs[\u,1]=-1
        \node at (\v-3,\w) {\larger[1]$-$};
        \else
        \node at (\v-3,\w) {\larger[1]$~\coeffs[\u,1]$};
        \fi
        \fi

        \else

        \ifnum\coeffs[\u,1]<0
        \pgfmathtruncatemacro{\ab}{-\coeffs[\u,1]}

        \ifnum \ab=1
        \node at (\v-3,\w) {\larger[1]$-$};
        \else
        \node at (\v-3,\w) {\larger[1]$-~\ab$};
        \fi

        \else
        \ifnum \coeffs[\u,1]=1
        \node at (\v-3,\w) {\larger[1]$+$};     
        \else
        \node at (\v-3,\w) {\larger[1]$+~\coeffs[\u,1]$};
        \fi
        \fi

        \fi

        \coordinate (P0) at (\v,2+\w);
        \fill (P0) circle (3pt) node[above right] {};
        
        \foreach \i in {1,...,\n} {
            \pgfmathparse{90+360/(\n+1)*(\i)}
            \let\angle\pgfmathresult
            \coordinate (P\i) at ({\v+2*cos(\angle)},{\w+2*sin(\angle)});
        }
        
        
            \foreach \i in {1,...,\n} {
                \draw[thick, black] (P\i) -- (P\diags[\u,\i]);
            }
    }
    \node at (0,3.5) {\larger[1]$\alpha_4^1 (4,2) + \alpha_4^1 (3,3) = $};
\end{tikzpicture}

}
\caption{The part of $\alpha_4^1$ made of two-component diagrams, with $6$ vertices in total. The combination $\alpha_4^1(3,3)$ consists of the last two diagrams only.}\label{alpha42}
\end{figure}
\newpage
\restoregeometry
\begin{figure}[h!]
\centerline{
\begin{tikzpicture}[scale=0.35]
    \setsepchar{;/,}       

\def\n{5}
\def\nnn{\n+1}
\readlist\diags{3,4,5,1,2,0,4,5,1,2,1;3,3,5,1,2,0,3,4,5,1,2;2,3,1,5,2,0,2,4,1,5,2;3,3,4,1,2,0,3,3,5,1,2;2,3,5,1,2,0,2,4,5,1,2;2,3,4,2,1,0,2,5,4,2,1;4,3,5,5,2,0,4,3,5,5,1;3,3,4,2,1,0,3,3,5,2,1;2,4,1,5,1,0,2,5,1,5,1;2,4,1,5,1,0,2,4,1,1,1;3,4,4,5,1,0,3,4,5,5,1;3,4,4,5,1,0,4,4,4,5,1;4,4,4,2,2,0,4,3,5,2,2;4,4,4,5,2,0,4,4,5,5,2;2,1,1,1,1,0,2,5,1,2,1;2,3,1,1,2,0,2,4,1,1,2;3,3,4,1,2,0,3,4,4,1,2;5,3,4,2,2,0,5,3,5,2,2;5,4,4,5,2,0,5,4,4,5,3;4,4,5,5,1,0,4,4,5,5,2;2,4,5,1,2,0,2,5,5,1,1;3,4,4,5,2,0,3,4,4,5,3;3,3,4,2,2,0,3,3,5,2,2;2,3,4,2,1,0,2,3,1,2,1;2,4,4,1,1,0,3,4,4,1,1;4,3,4,5,3,0,4,4,4,5,3;4,3,5,5,2,0,4,4,5,5,2;2,3,5,2,2,0,3,3,5,2,2;2,5,5,2,1,0,3,5,5,2,1;3,4,5,5,1,0,3,5,5,5,1}
\readlist\coeffs{1;-1;-1;-1;-1;1;-1;1;1;1;1;1;-1;1;1;1;1;1;-1;1;1;1;-1;1;1;1;-1;1;-1;-1}

    \pgfmathtruncatemacro{\nn}{\n-1}
    
    \foreach \u in {1,...,\diagslen} {
        
        \pgfmathtruncatemacro{\v}{6*Mod(\u-1,6)}
        \pgfmathtruncatemacro{\w}{-6*floor((\u-1)/6)}
        
        \draw[thick] (\v,\w) circle (2cm);
        
        \ifnum\u=1
        
        \ifnum\coeffs[\u,1]=1
        \else
        \ifnum\coeffs[\u,1]=-1
        \node at (\v-3,\w) {\larger[1]$-$};
        \else
        \node at (\v-3,\w) {\larger[1]$~\coeffs[\u,1]$};
        \fi
        \fi

        \else

        \ifnum\coeffs[\u,1]<0
        \pgfmathtruncatemacro{\ab}{-\coeffs[\u,1]}

        \ifnum \ab=1
        \node at (\v-3,\w) {\larger[1]$-$};
        \else
        \node at (\v-3,\w) {\larger[1]$-~\ab$};
        \fi

        \else
        \ifnum \coeffs[\u,1]=1
        \node at (\v-3,\w) {\larger[1]$+$};     
        \else
        \node at (\v-3,\w) {\larger[1]$+~\coeffs[\u,1]$};
        \fi
        \fi

        \fi

        \coordinate (P0) at (\v,2+\w);
        \fill (P0) circle (3pt) node[above right] {};
        
        \foreach \i in {1,...,\n} {
            \pgfmathparse{90+360/(\n+1)*(\i)}
            \let\angle\pgfmathresult
            \coordinate (P\i) at ({\v+2*cos(\angle)},{\w+2*sin(\angle)});
        }
        
        
\foreach \i [evaluate=\i as \j using {int(mod(\i,6))}] in {1,...,11} {
    \typeout{DEBUG i=\i, j=\j, u=\u}%
    \ifnum\i=6 \relax
    \else
        \draw[thick, black] (P\j) -- (P\diags[\u,\i]);
    \fi
}    }
    \node at (0,3.5) {\larger[1]$\alpha_4^1 (5) = $};

\end{tikzpicture}
}
\caption{The part of $\alpha_4^1$ made of connected diagrams with $5$ vertices.}\label{alpha5}
\end{figure}
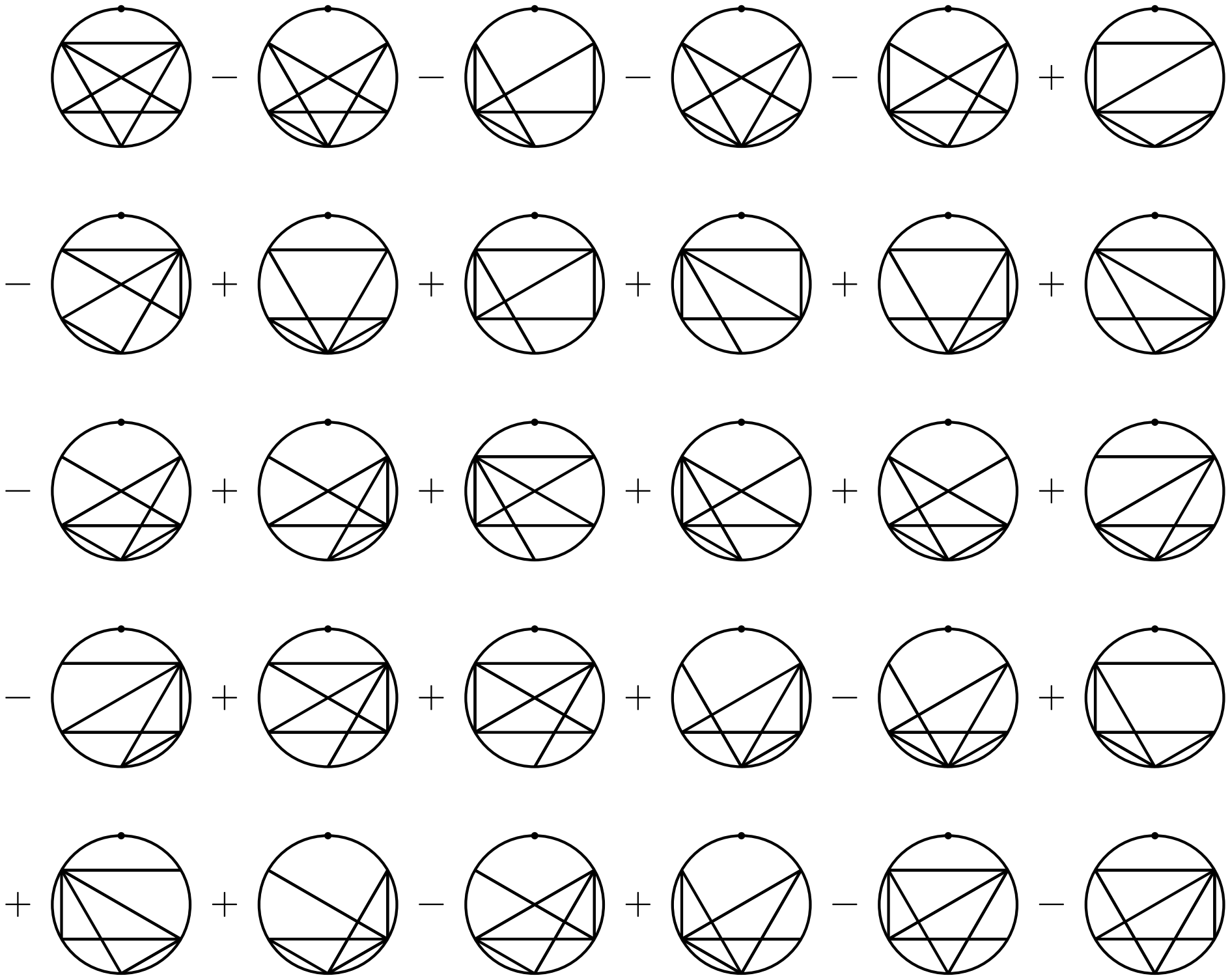

\bibliographystyle{alpha}
\bibliography{bibli}

\end{document}